\documentclass[11pt,a4paper]{amsart}
\usepackage[T1]{fontenc}
\usepackage{lmodern,amsmath,amssymb,amsthm,microtype}
\usepackage[hmargin=21mm,vmargin=19mm]{geometry}
\usepackage[hidelinks]{hyperref}
\usepackage{todonotes}
\hypersetup{pdfauthor={Sofia Brenner and Jan Hubička},pdftitle={Coherent EPPA for partial and complete Steiner triple systems}}
\usepackage{tikz}
\definecolor{sea}{RGB}{0,105,106}
\definecolor{rust}{RGB}{161,65,21}
\newtheorem{theorem}{Theorem}
\newtheorem{lemma}[theorem]{Lemma}
\theoremstyle{definition}
\newtheorem{example}[theorem]{Example}
\newtheorem{remark}[theorem]{Remark}
\newcommand{\A}{\mathbf A}
\newcommand{\B}{\mathbf B}
\newcommand{\F}{\mathcal F}
\newcommand{\K}{\mathcal K}
\DeclareMathOperator{\cl}{cl}
\date{}
\newif\ifshowvalidation
\newif\ifvalidationinline
\newcommand{\ValidationMarkersOff}{\showvalidationfalse}
\newcommand{\ValidationMarkersMargin}{\showvalidationtrue\validationinlinefalse}

\ValidationMarkersMargin
\ifdefined\SteinerPlain\ValidationMarkersOff\fi
\newcommand{\leanrepo}{https://github.com/janhubicka/lean-steiner-EPPA}
\newcommand{\leancommit}{46582f48d677edb51d9e9c0c5888d8ce1cef10d6}
\newcommand{\ValidationLink}[6]{%
  \ifshowvalidation
    \ifvalidationinline
      \todo[inline,color=#3]{\textbf{#1.}\enspace
        \href{#5}{\textbf{Lean statement}}\enspace\nolinkurl{#6}}%
    \else
      \marginpar[\raggedleft\href{#5}{%
        \textcolor{#2}{\sffamily\bfseries\scriptsize #4}}]{%
        \raggedright\href{#5}{%
        \textcolor{#2}{\sffamily\bfseries\scriptsize #4}}}%
    \fi
  \fi
}
\newcommand{\ValidationVerified}[2]{%
  \ValidationLink{Verified Lean statement}{green!45!black}{green!9}%
    {Lean\,\ensuremath{\checkmark}}{#1}{#2}}
\newcommand{\ValidationRelative}[2]{%
  \ValidationLink{Relative Lean verification}{green!55!black}{green!7}%
    {Lean\,rel.}{#1}{#2}}

\newcommand{\leanverifiedat}[3]{%
  \ValidationVerified{\leanrepo/blob/\leancommit/#1\#L#2}{#3}}
\newcommand{\leaninterfaceat}[3]{%
  \ValidationRelative{\leanrepo/blob/\leancommit/#1\#L#2}{#3}}

\begin{document}

\title[Coherent EPPA for Steiner triple systems]{Coherent EPPA for partial and complete\\ Steiner triple systems}
\authors{
\author[S. Brenner]{Sofia Brenner}
\address{Faculty of Mathematics and Computer Science\\ University of Leipzig\\ Germany}
\email{sofia.brenner@uni-leipzig.de}
\author[J. Hubi\v cka]{Jan Hubi\v cka}
\address{Department of Applied Mathematics (KAM)\\ Charles University\\ Prague, Czech Republic}
\email{hubicka@kam.mff.cuni.cz}
}

\begin{abstract}
We give a simple combinatorial proof that the class of partial Steiner triple systems has the \emph{coherent extension property for partial automorphisms} (coherent EPPA) with respect to closed subsystems.
If the input structure is a complete Steiner system, we construct an EPPA witness that is a complete Steiner system.
\end{abstract}

\maketitle

\section{Introduction}

A \emph{(partial) Steiner triple system} $\A=(A,E(\A))$ is a $3$-uniform
hypergraph in which each pair of vertices belongs to at most one edge.
It is \emph{complete} if each pair belongs to an edge.
A set $D\subseteq A$ is \emph{closed} if every edge meeting $D$ in at least two vertices is contained in $D$. 

Given finite structures $\A, \B$, the structure $\B$ is an \emph{EPPA witness} for $\A$ if $\A$ embeds as an induced substructure into $\B$ and every isomorphism between induced substructures of $\A$ (a so-called \emph{partial automorphism}) extends to an automorphism of $\B$.
The structure $\B$ is a \emph{coherent EPPA witness} if one can choose an extension $\hat{f}$ for every partial automorphism $f$ of $\A$ in such a way that $\widehat{gf} = \hat{g} \hat{f}$ for all partial automorphisms $f,g$ of $\A$ such that the domain of $g$ coincides with the image of $f$. 
A class of finite structures $\mathcal{C}$ has the \emph{extension property for partial automorphisms} (EPPA) if every structure in $\mathcal{C}$ has an EPPA witness in $\mathcal{C}$. 

For Steiner systems, we require the embedding into the witness to be closed and partial automorphisms to be isomorphisms between closed induced subsystems (also called \emph{strong subsystems}).
Otto, in his seminal work~\cite[Definition~5.9 and Theorem~5.10]{Otto}, gave a general EPPA construction via fully symmetric realisations of amalgamation patterns based on acyclic groupoids~\cite{OttoGroupoids}. From this work, it can be concluded that the class of finite partial Steiner systems has EPPA: the overlaps of the copies of the input are given by compositions of partial automorphisms, so are closed in both copies and the induced triples agree.
The same follows from Auinger, Bitterlich, and Otto~\cite[Proposition~4.20]{ABO}, by lifting pairs of translates to the free extension, where overlaps are given by reduced words in the partial automorphisms. EPPA for complete systems then follows by Cameron's completion (Section~\ref{full}).\par
In this note, we give a short, direct combinatorial proof that the class of partial Steiner systems has coherent EPPA. In particular, this answers the question raised in~\cite[Sections~5.2 and~6]{EHN}; see also the restatements in~\cite{HKN,BCHK,HKsurvey}. Our proof extends Herwig-Lascar's method of representing vertices by sets and provides explicit size bounds.

Our main result is the following:

\begin{theorem}\label{main}
Every finite partial Steiner triple system $\A$ embeds as a closed induced subsystem into a finite partial
Steiner triple system $\B$ so that every isomorphism $f$ between closed induced subsystems of $\A$
extends to an automorphism $\widehat f$ of $\B$. The extensions can be chosen
\emph{coherently}, that is, $\widehat{gf}=\widehat g\widehat f$ whenever
the range of $f$ is the domain of $g$.%
\leanverifiedat{SteinerEPPA/SteinerWitness.lean}{282}{System.coherent_eppa}
\end{theorem}

Additionally, we show that if $\A$ is complete, then the EPPA witness~$\B$ can be chosen complete as well (see Section~\ref{full}).
Moreover, we give bounds on the sizes of the constructed witnesses.

\section{EPPA witnesses for uniform hypergraphs}

We first recall the valuation construction for EPPA witnesses for ordinary uniform hypergraphs (see~\cite[Section~4]{HKN}).
For a uniform hypergraph, partial automorphisms are isomorphisms
between arbitrary induced subhypergraphs.

\begin{lemma}\label{ordinarylemma}
For every finite $k$-uniform hypergraph $(I,\F)$, $k\geq1$, there exists
a finite $k$-uniform hypergraph $(J,B)$ containing $(I,\F)$ as an induced
subhypergraph such that every partial automorphism of $(I,\F)$ extends
coherently to an automorphism of $(J,B)$.
Setting $m = |I|$, we have 
\[
              |B|=\binom{m}{k}\,2^{\,k\binom{m-1}{k-1}-1}.
\]
\end{lemma}

\begin{proof}
Put $\K=\binom{I}{k}$. A \emph{valuation function} for $i\in I$ is a
function
\[
                 \chi\colon\{T\in\K:i\in T\}\longrightarrow\{0,1\}.
\]
Let $J$ consist of all pairs $(i,\chi)$ with $\chi$ a valuation function
for $i$. For a $k$-element subset $X$ of $J$, let $T$ be its projection
to $I$. Put $X\in B$ if $|T|=k$ and
\begin{equation}\label{parity}
                 \mathbf 1_{\F}(T)+\sum_{(i,\chi)\in X}\chi(T)\equiv1
                       \pmod 2 .
\end{equation}
Here $\mathbf 1_{\F}$ is the indicator function of $\F$.
Identifying $i$ with $(i,0)$ gives $B[I]=\F$.

Let $p\colon P\to Q$ be a partial automorphism of $(I,\F)$.
Fix a numbering of each subset of $I$ once and for all.
Extend $p$ to a permutation $\sigma_p$ of $I$ by matching the elements
of $I\setminus P$ and $I\setminus Q$ with the same number.
These extensions are coherent.

For each $P\subseteq I$ and each $T\in\F$ not contained in $P$,
fix one $i\in T\setminus P$ and flip the bit $\chi(T)$ at every
point $(i,\chi)$ over $i$. Denote the resulting permutation of $J$ by
$\tau_P$. It is an involution fixing all points over $P$. It sends
the family defined by~\eqref{parity} to the family given by the same
formula with $\F$ replaced by $\F[P]$. Indeed, it changes the sum
exactly once for each such $T$ and leaves all other sums unchanged.

The permutation $\sigma_p$ acts on $J$ by sending $(i,\chi)$ to
$(\sigma_p i,\chi')$ where $\chi'(\sigma_p T)=\chi(T)$.
Since $p$ sends $\F[P]$ onto $\F[Q]$, this action takes the family
for $\F[P]$ to the family for $\F[Q]$. Consequently
\[
                    \widehat p=\tau_Q\,\sigma_p\,\tau_P
\]
is an automorphism of $(J,B)$ extending $p$. For $q$ with domain $Q$,
the two occurrences of $\tau_Q$ in $\widehat q\,\widehat p$ cancel,
giving $\widehat{qp}$.%
\leanverifiedat{SteinerEPPA/ValuationCount.lean}{351}{ordinary_uniform_coherent_eppa_with_size}
\end{proof}

\section{Coherent EPPA witnesses for Steiner systems}\label{sec:steiner}

Let $\A$ be a finite Steiner system with $A \neq \emptyset$. 
As in the construction of Herwig and Lascar~\cite[Section~4.1]{HL},
we represent vertices by sets. The key is to represent the closure of a pair
by all the sets contained in their union. For a family $\F$ put
$\F[S]=\{X\in\F:X\subseteq S\}$.

We now construct the EPPA witness $\B$ for $\A$. 
The vertices of $\B$ are the members of a finite family~$B$ of
$k$-sets, chosen below.
Distinct $X,Y,Z\in B$ form an edge of $\B$ if
\begin{equation}\label{edge}
       B[X\cup Y]=B[Y\cup Z]=B[Z\cup X]=\{X,Y,Z\}.
\end{equation}

The third vertex of an edge through $X,Y$ is the unique
element of $B[X\cup Y]\setminus\{X,Y\}$. 
This ensures that a pair of vertices is contained in at most one edge.%
\leanverifiedat{SteinerEPPA/Family.lean}{42}{FamilyPoint.edge_unique}
Every permutation preserving the family $B$ induces an automorphism of $\B$.

We now construct the vertex set of $\B$. 
Choose a list $(C_i)_{i\in I}$ of closed subsets of $A$ such that every closed set is an intersection of members of the list and the number of members containing a closed set~$D$ depends only on $|D|$.
To obtain such a list, we process the closed sets in decreasing order according to their size.
At each size, take the largest current count and add copies of each set of this size to bring its count to one more than this maximum.%
\leanverifiedat{SteinerEPPA/FiniteSets.lean}{148}{System.exists_balanced_closed_list and closedList_intersection}

For $x\in A$ and $S\subseteq A$ put
\[
        X_x=\{i\in I:x\notin C_i\},\qquad U_S=\bigcup_{x\in S}X_x .
\]
Since singletons are closed, the $X_x$ have the same size $k$.%
\leanverifiedat{SteinerEPPA/FiniteSets.lean}{216}{System.supportCount_eq}
Writing $\cl(S)$ for the closure of $S$, we have
\begin{equation}\label{closure}
            X_y\subseteq U_S\quad\Longleftrightarrow\quad y\in\cl(S).
\end{equation}
Indeed, both assertions say that every $C_i$ containing $S$ contains $y$.%
\leanverifiedat{SteinerEPPA/Supports.lean}{19}{System.support_subset_iff_closure}
Hence the $X_x$ are nonempty and distinct.%
\leanverifiedat{SteinerEPPA/Supports.lean}{43}{System.support_nonempty and support_injective} Put $\F=\{X_x:x\in A\}$.
Lemma~\ref{ordinarylemma} then gives a finite coherent EPPA-witness $(J,B)$ for the ordinary $k$-uniform hypergraph $(I,\F)$, with $I\subseteq J$ and $B[I]=\F$. We embed $x \in \A$ as $X_x$.

This construction enables us to prove Theorem~\ref{main}.

\begin{proof}[Proof of Theorem~\ref{main}]

Let $\A$ be a finite Steiner system. 
We may assume $A \neq \emptyset$. 
Let $\B$ be the structure constructed above. 

For distinct $x,y\in A$, by~\eqref{closure},
\[
          B[X_x\cup X_y]=\{X_z:z\in\cl(\{x,y\})\}.
\]
The closure of a pair is either the pair itself or the unique edge containing
it.%
\leanverifiedat{SteinerEPPA/Basic.lean}{74}{System.closure_pair} Thus~\eqref{edge} gives precisely the required edges and the image is closed.%
\leanverifiedat{SteinerEPPA/SteinerWitness.lean}{141}{Prepared.embed_edge_iff and embed_closed}

Now let $f\colon D\to E$ be a partial automorphism of $\A$.
For each closed $F\subsetneq D$ match the indices with $C_i\cap D=F$
to those with $C_i\cap E=f[F]$ by fixed numberings of these classes.
The classes have equal sizes. Indeed, the counts of $C_i$ containing
$F$ and $f[F]$ agree. All intersections are closed, and $f$ matches
the closed subsets of $D$ and $E$. Subtracting the counts for strict
supersets in decreasing order of size gives the claim.%
\leanverifiedat{SteinerEPPA/TraceTransport.lean}{208}{PartialAuto.trace_class_count}

This gives a bijection $p_f\colon U_D\to U_E$ sending $X_x$ to $X_{f(x)}$
for $x\in D$. By~\eqref{closure}, $\F[U_D]=\{X_x:x\in D\}$ and similarly
for $E$. Hence $p_f$ is a partial automorphism of $(I,\F)$.
Take its coherent extension $\widehat p_f$ to $(J,B)$ and put
$\widehat f(X)=\widehat p_f[X]$ for $X\in B$.
This extends $f$ coherently since matching equal numbers gives
$p_{gf}=p_g p_f$.%
\leanverifiedat{SteinerEPPA/SteinerWitness.lean}{205}{Prepared.extend_coherent}
\end{proof}

We now give some examples. 
For simplicity, we write $23$ for $\{2,3\}$ and similarly for other sets.

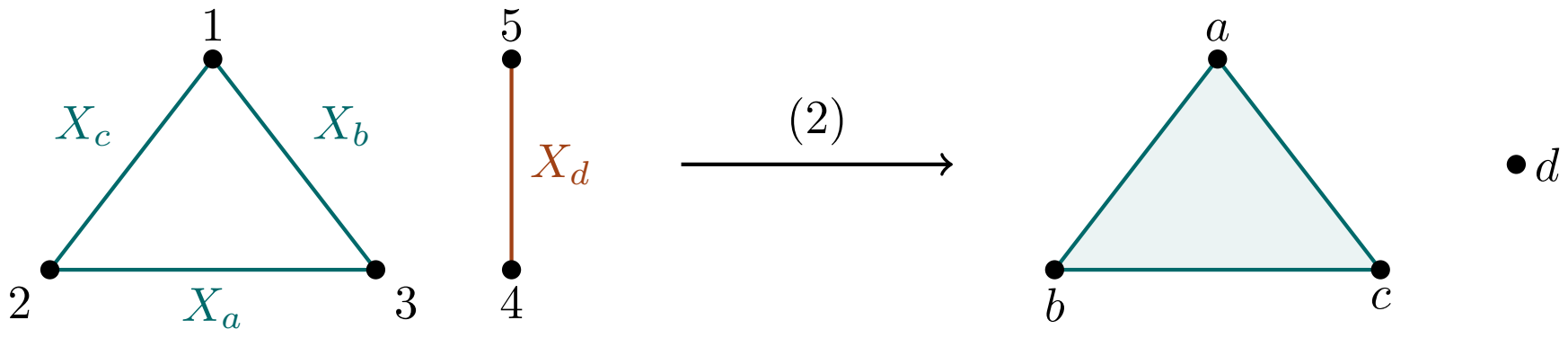
\begin{figure}[!ht]
\centering
\begin{tikzpicture}[x=1cm,y=1cm,font=\small]
\draw[sea,thick] (0,0)--(2.4,0)--(1.2,1.55)--cycle;
\draw[rust,thick] (3.4,0)--(3.4,1.55);
\foreach \x/\y/\v/\pos in {0/0/2/below left,2.4/0/3/below right,1.2/1.55/1/above,3.4/0/4/below,3.4/1.55/5/above}{
 \fill (\x,\y) circle (2pt);\node[\pos] at (\x,\y) {$\v$};}
\node[below,sea] at (1.2,0) {$X_a$};
\node[above right,sea] at (1.8,.775) {$X_b$};
\node[above left,sea] at (.6,.775) {$X_c$};
\node[right,rust] at (3.4,.775) {$X_d$};
\draw[->,thick] (4.65,.775)--(6.65,.775) node[midway,above] {\eqref{edge}};
\draw[sea,thick,fill=sea!8] (7.4,0)--(9.8,0)--(8.6,1.55)--cycle;
\foreach \x/\y/\v/\pos in {7.4/0/b/below,9.8/0/c/below,8.6/1.55/a/above,10.8/.775/d/right}{
 \fill (\x,\y) circle (2pt);\node[\pos] at (\x,\y) {$\v$};}
\end{tikzpicture}
\caption{The edges on the left are the vertices on the right. Any two
edges of the triangle cover precisely the same three edges.}\label{onefig}
\end{figure}

\begin{example}\label{one}
Let $\A$ have vertices $a,b,c,d$ and the single edge $abc$. Take
\[
       (C_1,C_2,C_3,C_4,C_5)=(ad,bd,cd,abc,abc).
\]
Each vertex occurs three times. Each closed pair occurs once and every
closed set is an intersection of sets in the list. We obtain
\[
             X_a=23,\quad X_b=13,\quad X_c=12,\quad X_d=45.
\]
Thus $(I,\F)$ is a triangle and a disjoint edge (Figure~\ref{onefig}).
For $k=2$, condition~\eqref{edge} simply says that three edges of a graph
form a triangle. In particular $B[123]=\{12,13,23\}$, while
$B[2345]=\{23,45\}$.
\end{example}

\begin{example}\label{two}
Let $A=\{a,b,c,d,e\}$ and take the two edges $D=abc$ and $E=cde$.
Use the seven closed sets in Figure~\ref{twofig}.
Each vertex occurs three times. Each closed pair and each edge occurs
once. The singletons are intersections of the displayed sets, for example
$\{a\}=D\cap ad$, and $ad\cap be=\emptyset$.

\begin{figure}[!ht]
\centering
\begin{tikzpicture}[x=1cm,y=.56cm,font=\small]
\draw[sea,thick,fill=sea!8] (-6,4.7)--(-6,1.3)--(-3.9,3)--cycle;
\draw[rust,thick,fill=rust!8] (-1.8,4.7)--(-1.8,1.3)--(-3.9,3)--cycle;
\node[sea] at (-5.35,3) {$D$};
\node[rust] at (-2.45,3) {$E$};
\foreach \x/\y/\v/\pos in {-6/4.7/a/above left,-6/1.3/b/below left,-3.9/3/c/above,-1.8/4.7/d/above right,-1.8/1.3/e/below right}{
 \fill (\x,\y) circle (2pt);\node[\pos=1pt] at (\x,\y) {$\v$};}
\foreach \x/\lab in {1/abc,2/cde,3/ad,4/ae,5/bd,6/be,7/c}{
 \node at (\x,6.95) {$\x$};\node at (\x,5.98) {$\lab$};}
\node at (-.05,6.95) {$i$};\node at (-.05,5.98) {$C_i$};
\foreach \y/\v/\xs in {
 5/a/{2,5,6,7},4/b/{2,3,4,7},3/c/{3,4,5,6},2/d/{1,4,6,7},1/e/{1,3,5,7}}{
 \node at (-.05,\y) {$X_{\v}$};
 \foreach \x in \xs {
   \fill[sea!12] (\x-.48,\y-.46) rectangle (\x+.48,\y+.46);
   \fill[sea] (\x,\y) circle (2pt);}}
\foreach \x in {1,...,6}\draw[gray!55] (\x+.5,.5)--(\x+.5,5.5);
\foreach \y in {1,...,4}\draw[gray!55] (.5,\y+.5)--(7.5,\y+.5);
\draw[gray] (.5,.5) rectangle (7.5,5.5);
\draw[sea,thick,rounded corners=1pt] (.54,2.54) rectangle (1.46,5.46);
\draw[rust,thick,rounded corners=1pt] (1.54,.54) rectangle (2.46,3.46);
\end{tikzpicture}
\caption{Each row of the table gives a four-element set $X_x$. Any two of the
first three rows cover all columns except $1$. Any two of the last
three cover all columns except $2$.}\label{twofig}
\end{figure}

The unions $X_a\cup X_b=234567$ and $X_a\cup X_d=124567$ have the
same size. Nevertheless,
\[
   B[234567]=\{X_a,X_b,X_c\},\qquad B[124567]=\{X_a,X_d\}.
\]
Indeed, $3$ belongs to each of $X_b,X_c,X_e$. Thus no other member
of $\F$ is contained in $X_a\cup X_d$, and $B[I]=\F$.

Now consider the partial automorphism $f\colon D\to E$ given by
$a\mapsto c$, $b\mapsto d$, $c\mapsto e$. It sends the unique vertex
of degree two to a vertex of degree one, so it cannot extend to an
automorphism of $\A$. Matching indices in increasing order gives
\[
\begin{array}{c|ccc}
F & a & b & c\\ \hline
\{i:C_i\cap D=F\} & 3,4 & 5,6 & 2,7\\
\{i:C_i\cap E=f[F]\} & 1,7 & 3,5 & 4,6
\end{array}
\qquad
p_f=\begin{pmatrix}
 2&3&4&5&6&7\\
 4&1&7&3&5&6
\end{pmatrix}.
\]
In particular $p_f[2567]=3456=X_c$, $p_f[2347]=1467=X_d$ and
$p_f[3456]=1357=X_e$. An automorphism extending $p_f$ sends the other
triple through $X_c$ to a second triple through $X_e$ in $\B$.
\end{example}

We now determine the size of the resulting EPPA witnesses. 

\begin{lemma}
Let $\A$ be a finite partial Steiner system with $A\neq\emptyset$ and set $n = |A|$. Let $m = |I|$, where~$I$ denotes the index set constructed in Section~\ref{sec:steiner}, and let $\B$ be the resulting Steiner system. 
Then \[
m\leq a_n=n!\sum_{j=0}^n \frac{1}{j!} \qquad \text{and} \qquad |B| \leq \binom{m}{k}\,2^{\,k\binom{m-1}{k-1}-1}.\]

If $\A$ is complete, we have 
\[
              m\le\prod_{j=0}^{h-1}\frac{n+1}{2^j}
               =\frac{(n+1)^h}{2^{\binom h2}},
\]
where $h=\lfloor\log_2(n+1)\rfloor$.
\end{lemma}

\begin{proof}
Given $m$, the bound for $B$ is given by Lemma~\ref{ordinarylemma}.

The procedure to compute the list $(C_i)_{i \in I}$ in Section~\ref{sec:steiner} gives
$m\leq n!\sum_{j=0}^{n}1/j!$.
To see this, put $a_0=1$ and $a_t=1+t a_{t-1}$. A closed set $D$
with $t$ vertices outside it is contained in at most $a_t$ members
of the list, by induction on $t$. Indeed, each proper closed superset
of $D$ contains $\cl(D\cup\{x\})$ for some $x\notin D$, giving at most
$t a_{t-1}$ occurrences before we add copies at this size.
Taking $D=\emptyset$ gives $m\leq a_n=n!\sum_{j=0}^n1/j!$.%
\leanverifiedat{SteinerEPPA/SizeArithmetic.lean}{216}{SizeArithmetic.balancedList_factorial_sum_bound}

Now assume that $\A$ is a complete Steiner triple system. 
If $D\subsetneq E$ are closed, then $|E|\ge 2|D|+1$. Indeed, fix $x\in E\setminus D$.
The third points on the triples through $x$ and $y\in D$ are distinct
and lie in $E\setminus(D\cup\{x\})$.%
\leanverifiedat{SteinerEPPA/Bounds.lean}{20}{System.closed_growth}
We claim that
\[
              m\le\prod_{j=0}^{h-1}\frac{n+1}{2^j}
               =\frac{(n+1)^h}{2^{\binom h2}}.
\]
Let $b_j$ be the maximum of $|\{i:D\subseteq C_i\}|$ over closed
$D$ with $|D|\ge 2^j-1$. Then $b_h=1$, since only $A$ has size at least
$2^h-1$. For a closed $D$ of size $s\ge 2^j-1$ each entry strictly
containing $D$ contains at least $s+1$ points outside $D$. Each such
point $x$ is counted in at most $b_{j+1}$ of these entries, since
$|\cl(D\cup\{x\})|\ge 2s+1$. Thus the procedure described in Section~\ref{sec:steiner} gives, for $j<h$,
\[
 b_j\le 1+\left(\frac{n+1}{2^j}-1\right)b_{j+1}
     \le \frac{n+1}{2^j}b_{j+1},
\]
using $(n-s)/(s+1)\le(n+1)/2^j-1$. Now $m=b_0$ gives the claim.%
\leanverifiedat{SteinerEPPA/ListBounds.lean}{550}{System.balancedList_complete_bound}
\end{proof}

In particular,
\[
 |B|\le 2^{2^{O(n!)}},\qquad
 |B|\le 2^{2^{n^{\frac12\log_2 n+O(1)}}}
 \quad\text{if $\A$ is complete}.
\]
Indeed, $a_n<3n!$, and $|B|\le 2^{2^{2m}}$ since
$\binom{m}{k}\le 2^m$ and $k\binom{m-1}{k-1}\le m2^{m-1}$.
In the complete case, putting $L=\log_2(n+1)$, we have
$hL-\binom h2\le L(L+1)/2$, hence $m\le(n+1)^{(L+1)/2}$.%
\leanverifiedat{SteinerEPPA/ValuationCount.lean}{409}{System.canonical_ordinary_bound and canonical_ordinary_complete_bound (explicit integer bounds)}

\section{Complete Steiner triple systems}\label{full}
In a complete Steiner triple system the closed sets are precisely the
subsystems, including the empty set and singletons.
We now show that the partial EPPA witness $\B$ constructed in Theorem~\ref{main} can be completed to a complete Steiner system, preserving coherence.

\begin{theorem}\label{complete}
Every finite complete Steiner triple system $\A$ has a finite complete
coherent EPPA-witness.%
\leanverifiedat{SteinerEPPA/Cameron.lean}{572}{Cameron.complete_coherent_eppa}
\end{theorem}

\begin{proof}
Take the partial witness $\B$ of Theorem~\ref{main} and identify $\A$
with its image. By Cameron's
construction~\cite[Section~2 and the paragraph following Theorem~2]{Cam}, there is a finite complete system
$\mathbf C$ containing $\B$ as an induced hypergraph, together with a
homomorphism
$
 s\colon\operatorname{Aut}(\B)\longrightarrow\operatorname{Aut}(\mathbf C)$ such that $s(g)|_B=g$.
Every pair in $A$ already has its third vertex in $A$, so $A$ is closed
in $\mathbf C$. For each partial automorphism $f$ of $\A$ take
$s(\widehat f)$. 
The coherence follows from
$s(\widehat{gf})=s(\widehat g)s(\widehat f)$.%
\leanverifiedat{SteinerEPPA/Cameron.lean}{566}{Cameron.equivariant_completion and complete_coherent_eppa}
\end{proof}

\smallskip\noindent\textbf{The order of the witness.}
Cameron~\cite[Theorem~2 and its proof]{Cam} also extends the action of
the automorphism group of a complete system of order $v$ to a complete
system of any order $w>6v^2$ with $w\equiv1,3\pmod 6$. Composing the
extensions as above gives coherent witnesses of all these orders, starting
from any complete witness of order $v$.%
\leaninterfaceat{SteinerEPPA/CameronOrders.lean}{346}{System.witness_large_order_of_DoyenWilson (relative to Doyen--Wilson)}

\begin{remark}
A pair uncovered in $\B$ acquires a third vertex outside $B$, so the
intermediate copy of $\B$ need only be induced. For the partial
automorphisms of $\A$, however, closedness is essential. Consider the
partial system on six distinct vertices $a,b,c,d,e,f$ with triples $abc$ and $cde$ only.
The map fixing $a,b,d$ and sending $e$ to $f$ is an isomorphism
between two induced four-point systems with no triples.
It cannot extend to any Steiner triple system containing this one:
fixing $a,b$ forces $c$ to be fixed, and then fixing $c,d$ forces $e$ to be fixed.
The obstruction persists after embedding the example into a complete Steiner system as an induced subsystem.
\end{remark}

\section{A smaller complete witness}\label{smaller}
We can encode each vertex of $\B$ by its valuation functions. Two triples may then give the same three sums
$b+c,a+c,a+b$. We distinguish them by their unions.

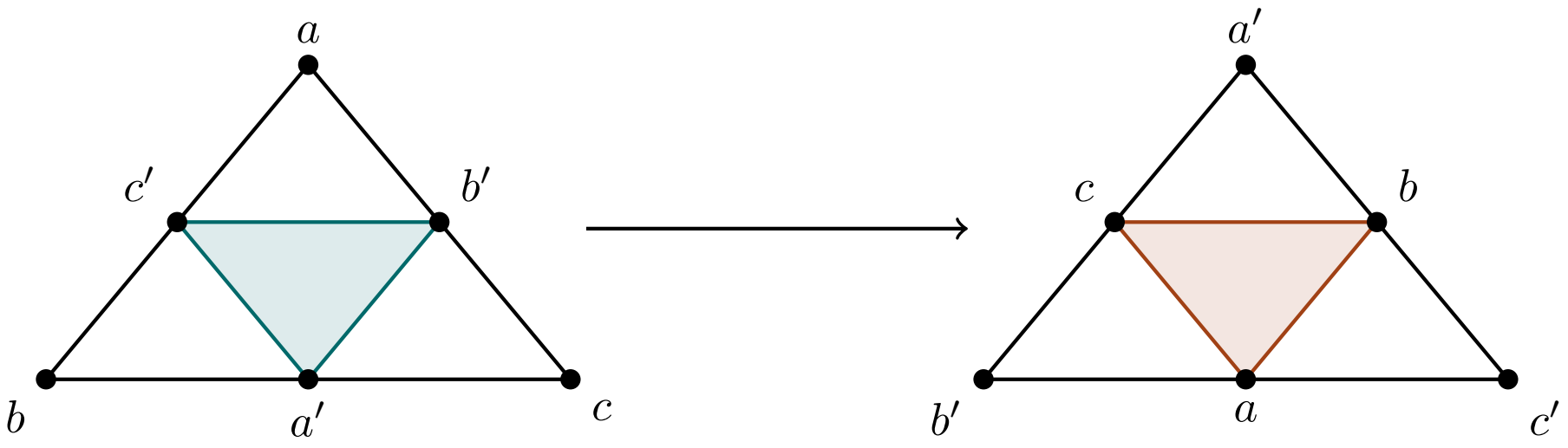
\begin{figure}[!ht]
\centering
\begin{tikzpicture}[x=1cm,y=1cm,font=\small]
\foreach \offset/\topv/\leftv/\rightv/\bottom/\rightmid/\leftmid/\col in
 {0/a/b/c/{a'}/{b'}/{c'}/sea,7.15/{a'}/{b'}/{c'}/a/b/c/rust}{
 \begin{scope}[xshift=\offset cm]
 \coordinate (P) at (0,2.4);
 \coordinate (Q) at (-2,0);
 \coordinate (R) at (2,0);
 \coordinate (S) at (0,0);
 \coordinate (T) at (1,1.2);
 \coordinate (U) at (-1,1.2);
 \draw[thick] (P)--(Q)--(R)--cycle;
 \draw[thick,\col,fill=\col!13] (S)--(T)--(U)--cycle;
 \foreach \pt/\lab/\pos in {P/\topv/above,Q/\leftv/below left,R/\rightv/below right,
 S/\bottom/below,T/\rightmid/above right,U/\leftmid/above left}{
  \fill (\pt) circle(2.2pt);
  \node[\pos=1pt] at (\pt) {$\lab$};}
 \end{scope}}
\draw[->,thick] (2.12,1.15)--(5.03,1.15);
\end{tikzpicture}
\caption{The three sides of the outer triangle give three triples.
The shaded triangle gives the fourth. In both configurations the only
uncovered pairs are $aa'$, $bb'$ and $cc'$.}\label{pasch}
\end{figure}

The \emph{Pasch switch} in
Figure~\ref{pasch} replaces four triples on six distinct points by four others.
\[
 \{abc',\,acb',\,bca',\,a'b'c'\}
 \quad\longrightarrow\quad
 \{abc,\,ab'c',\,ba'c',\,ca'b'\}.
\]
Both sides cover exactly the same pairs, each once.%
\leanverifiedat{SteinerEPPA/Pasch.lean}{34}{Pasch.pair_coverage and new_unique}

\begin{theorem}\label{bound}
Let $\A$ be a complete Steiner triple system of order at least three. Let $N$ be the size of the
partial EPPA witness constructed in Theorem~\ref{main}.
Then $\A$ has a complete coherent EPPA-witness
of order less than $N^4$, and one of every order $w>6N^8$ with
$w\equiv1,3\pmod 6$.%
\leaninterfaceat{SteinerEPPA/CameronOrders.lean}{394}{System.canonical_complete_sizes_of_DoyenWilson (relative to Doyen--Wilson)}
\end{theorem}

\begin{proof}
We use the notation from Section~\ref{sec:steiner}. Put $r=\binom{m-1}{k-1}$, $d=1+m(1+r)$ and $V=\mathbb F_2^d$.%
\leanverifiedat{SteinerEPPA/Cardinality.lean}{306}{Prepared.smallSystem_binomial_order_bound}
If $S\subseteq J$ contains at most one point over each $i\in I$, encode it by
\[
 v(S)=\bigl(1,(v_i(S))_{i\in I}\bigr),\qquad
 v_i(S)=
 \begin{cases}
 (1,\chi)&\text{if }(i,\chi)\in S,\\
 (0,0)&\text{otherwise.}
 \end{cases}
\]
Each $X\in B$ has such a code by~\eqref{parity}. So does the union
$U_e=X\cup Y\cup Z$
of each triple $e=\{X,Y,Z\}$ of $\B$. Indeed, by~\eqref{edge} every point
of $U_e$ lies in at least two of $X,Y,Z$. Thus any two points of $U_e$
occur together in one of these sets. Moreover $B[U_e]=e$, so the vectors
$t_e=v(U_e)$ are distinct and differ from $o=v(\emptyset)$.%
\leanverifiedat{SteinerEPPA/UnionTags.lean}{180}{Parity.triple_tag_identifies and triple_tag_ne_empty}

The extensions in Lemma~\ref{ordinarylemma} act linearly on $V$.
A relabelling permutes the blocks and the bit positions within them. A flip
in block $i$ adds its first bit to the selected bit. These maps send
$v(S)$ to the code of the image of $S$ and fix $o$. They compose coherently
since the codes of the empty set and the singletons span $V$.%
\leanverifiedat{SteinerEPPA/CodeAction.lean}{173}{Parity.codeExtension_add, codeExtension_encode, codeExtension_empty and uniformCodeExtension_coherent}

\smallskip\noindent\emph{Construction.}
Let $P=V\setminus\{0\}$, with Steiner operation $x*y=x+y$ for $x\ne y$
and $x*x=x$. Start with the direct product $P\times P$, with the operation
applied in each coordinate. Represent $X\in B$ by $(v(X),o)$.

For $e=\{X,Y,Z\}$ write $a=v(X)$, $b=v(Y)$ and $c=v(Z)$.
We want to make the switch of Figure~\ref{pasch} on
\[
 (a,o),\ (b,o),\ (c,o)
 \qquad\text{and}\qquad
 (b+c,t_e),\ (a+c,t_e),\ (a+b,t_e).
\]
The last three form a triple since their first coordinates sum to zero
and their second coordinates agree. To obtain the other three triples
on the left of the figure, consider the triples projecting onto
$\{a,b,a+b\}$ in the first coordinate. In these triples alone interchange
$(a+b,o)$ and $(a+b,t_e)$. This preserves pair coverage, since these
triples cover precisely the pairs between the three fibres, each once.
It puts $(a,o),(b,o),(a+b,t_e)$ in a triple. Do the same for $b,c$ and $c,a$.%
\leanverifiedat{SteinerEPPA/TaggedProduct.lean}{196}{TaggedProduct.Data.outer_edge and inner_edge}

Each projection $\{a,b,a+b\}$ determines the original pair by its two
vectors starting with $1$. Thus each projection is used at most once.
The three sums $b+c,a+c,a+b$ start with $0$, so their triple in the
fibre over $t_e$ is untouched. Even if two triples give the same three
sums, their second coordinates $t_e$ distinguish them. We can therefore
make all the switches simultaneously.%
\leanverifiedat{SteinerEPPA/TaggedPasch.lean}{209}{TaggedProduct.Data.blocks_compatible}

Before the switches no triple consists of three represented points,
since their distinct first coordinates all start with $1$. Each switch
inserts just one such triple. Thus the resulting complete system induces
$\B$ on the represented points. Each linear map $L$ above acts by $(x,y)\mapsto(Lx,Ly)$
on the product. It fixes $o$ and sends $t_e$ to the code of the union
of the image triple. It therefore respects the interchanges and switches.
These automorphisms extend the given maps coherently, and $A$ is closed
since $\A$ is complete.%
\leanverifiedat{SteinerEPPA/SmallCompletion.lean}{224}{System.Prepared.smaller_witness}

\smallskip\noindent\emph{Counting.}
Every proper closed subset of $\A$ has size at most $(n-1)/2$
by Section~\ref{sec:steiner}. The list contains $A$ once and $\emptyset$
at least once. Counting incidences gives
$n(m-k)\le n+(m-2)(n-1)/2$, hence $2k>m$.%
\leanverifiedat{SteinerEPPA/WitnessBounds.lean}{188}{System.balancedList_support_majority}
Since $m\ge n+2\ge5$ and $k<m$, we have $r\ge m-1$ and
\[
  2\log_2 N-d=(2k-m)r+2\log_2\binom{m}{k}-m-3
                  \ge 2\log_2 m-4>0 .
\]
Thus $(2^d-1)^2<N^4$.%
\leanverifiedat{SteinerEPPA/CameronOrders.lean}{376}{System.canonical_smaller_complete_order}
The assertion for $w>6N^8$ follows from Section~\ref{full}.
\end{proof}

In particular, for a complete Steiner triple system of order $n$, the bound
$2^{2^{n^{\frac12\log_2 n+O(1)}}}$ also holds for the order of the complete
EPPA-witness and for the threshold for all admissible orders.%
\leaninterfaceat{SteinerEPPA/CameronOrders.lean}{363}{System.canonical_readable_large_orders_of_DoyenWilson and canonical_readable_complete_order (integer bounds; threshold relative to Doyen--Wilson)}

\section*{AI statement}
The proof was obtained without AI assistance.
ChatGPT 6.2 Sol was used to assist with writing up the proof and with Lean validation.

\section*{Acknowledgements}
We thank Mat\v ej Kone\v cný and Jaroslav Ne\v set\v ril for helpful discussions.
Sofia Brenner was partly supported by a postdoctoral
fellowship from the German Academic Exchange Service (DAAD).
Jan Hubi\v cka was supported by project 25-15571S of the
Czech Science Foundation (GA\v CR) and by a project that has received
funding from the European Research Council (ERC) under the European
Union's Horizon 2020 research and innovation programme (grant agreement
no.~810115, DYNASNET).

\end{document}